\documentclass[11pt]{amsart}
\usepackage[margin=1.1in]{geometry}
\usepackage{amsmath,amssymb,amsthm}
\usepackage{enumitem}
\usepackage[hidelinks]{hyperref}

\newtheorem{theorem}{Theorem}[section]
\newtheorem{lemma}[theorem]{Lemma}

\theoremstyle{definition}
\newtheorem{definition}[theorem]{Definition}
\theoremstyle{remark}
\newtheorem{remark}[theorem]{Remark}

\newcommand{\N}{\mathbb{N}}
\newcommand{\Z}{\mathbb{Z}}
\newcommand{\cA}{\mathcal{A}}
\newcommand{\cB}{\mathcal{B}}
\newcommand{\cD}{\mathcal{D}}
\newcommand{\cG}{\mathcal{G}}
\newcommand{\cR}{\mathcal{R}}
\newcommand{\cU}{\mathcal{U}}
\newcommand{\cV}{\mathcal{V}}
\newcommand{\cW}{\mathcal{W}}
\newcommand{\cZ}{\mathcal{Z}}
\newcommand{\tens}[1]{^{#1\otimes}}   % iterated tensor product
\newcommand{\psum}[1]{^{#1\oplus}}    % iterated pseudo-sum

\begin{document}
	\title{An ultrafilter proof of the polynomial van der Waerden theorem}
	\author{Ujjal Kumar Hom}
	\address{Siliguri, Darjeeling District, West Bengal-734425, India}
	\email{homujjalkumar@gmail.com / rs\_ujjal@nbu.ac.in}
	\begin{abstract}
		An ultrafilter approach is developed to obtain a new proof of the polynomial extension of van der Waerden's theorem, employing the notions of tensor products and pseudo-sums of ultrafilters. 
	\end{abstract}
\maketitle

%======================================================================
\section{Introduction and Preliminaries}
Ramsey theory deals with the existence of structured configurations in arbitrary finite coloring of mathematical objects. One of its fundamental results is van der Waerden's theorem, which asserts that every finite coloring of the natural numbers contains arbitrarily long monochromatic arithmetic progressions. The original proof, due to van der Waerden \cite{1}, is based on an ingenious double induction. Several alternative proofs have subsequently been developed, including Shelah’s proof \cite{2}, which provides primitive recursive bounds for van der Waerden numbers. An important development was the introduction of ultrafilter methods into the study of van der Waerden's theorem. An algebraic proof was obtained by Bergelson, Furstenberg, Hindman and Katznelson \cite{3}, using minimal idempotent ultrafilters in the compact right-topological additive semigroup $(\beta\mathbb N,+)$, where $\beta\mathbb N$ denotes the space of ultrafilters on ${\mathbb{N}}$. Subsequently, Bergelson and Hindman \cite{4} established that every member of a minimal idempotent ultrafilter contains arbitrarily long arithmetic progressions. Other approaches were developed by Di Nasso \cite{5}, and Fernández-Bretón \cite{6}.  In particular, Di Nasso \cite{7} recently presented a new ultrafilter proof of the classical theorem based on tensor products and pseudo-sums of ultrafilters, without using minimal idempotent ultrafilters.

A natural extension of this problem arises when the linear expressions defining an arithmetic progression are replaced by integer polynomials. More precisely, given integer polynomials \(P_1,\ldots,P_{\l}\) satisfying \(P_j(0)=0\), one may ask whether every finite coloring of the integers admits a monochromatic configuration of the form
\[
\{a,a+P_1(d),\ldots,a+P_{\l}(d)\}.
\]
An affirmative answer was established by Bergelson and Leibman \cite{8} through their polynomial extensions of van der Waerden's and Szemerédi's theorems. Their work, based on methods from topological dynamics and PET-induction, provides a fundamental contribution to polynomial Ramsey theory. On the other hand, combinatorial approaches, including those developed by Walters \cite{9}, demonstrate that polynomial monochromaticity can also be established through finite combinatorial arguments. These different perspectives reveal the richness of polynomial Ramsey theory and suggest that the underlying partition-regularity phenomena admit several distinct mathematical interpretations.

The present paper develops an ultrafilter approach to polynomial extensions of van der Waerden's theorem. The approach is based on an inductive construction involving the algebraic operations on ultrafilters, particularly tensor products and pseudo-sums. More precisely, for a finite family $\mathcal A$ of integer polynomials vanishing at zero, the partition-regularity statement $S(\mathcal A)$ is established. This statement asserts that every finite coloring of $\mathbb Z$ admits $a\in\mathbb Z$ and $d\in\mathbb N$ such that
\[
a,\quad a+P(d)\quad(P\in\mathcal A)
\]
all belong to the same color class. Consequently, for every finite coloring of $\mathbb N$ and every finite family of integer polynomials $P_1,\ldots,P_{\l}$ satisfying $P_j(0)=0$, there exist $a,d\in\mathbb N$ for which
\[
a,\ a+P_1(d),\ldots,a+P_{\l}(d)
\]
are monochromatic. The main difficulty lies in extending the inductive construction from the linear setting to arbitrary polynomial expressions. While the linear case is closely related to the classical induction underlying arithmetic progressions, the general polynomial case requires a more elaborate inductive argument to accommodate the additional algebraic structure of the polynomial expressions.

Throughout the paper, familiarity with the basic notions and properties of ultrafilters is assumed; the reader is referred to \cite{6,10} for a detailed account. For the sake of completeness, a few definitions are recalled below, primarily to establish the notation used subsequently. Throughout, $\mathbb N$ and $\mathbb Z$ denote the sets of natural numbers and integers, respectively.

The relevance of ultrafilters to partition-regularity stems from the following fundamental property. If $\mathcal U$ is an ultrafilter on a non-empty set $X$ and
\[
X_0=C_1\cup\cdots\cup C_r
\]
is a finite partition of some $X_0\in\mathcal U$, then exactly one of the sets $C_1,\ldots,C_r$ belongs to $\mathcal U$.

Let $I$ and $J$ be non-empty sets. The following constructions provide basic methods for obtaining new ultrafilters from given ones.
\begin{itemize}
	\item If ${\mathcal{U}}$ is an ultrafilter on $I$ and $f:I\to J$ is a function, then the \textit{image ultrafilter} $f({\mathcal{U}})$ on $J$ is defined by setting $A\in f({\mathcal{U}})\iff f^{-1}(A)\in {\mathcal{U}}$ for every $A\subseteq J$.
	\item If $\mathcal{U}$ and $\mathcal{V}$ are ultrafilters on the sets
	$I$ and $J$, respectively, the \textit{tensor product}
	$\mathcal{U}\otimes\mathcal{V}$ is the ultrafilter on the Cartesian
	product $I\times J$ defined by setting
	\[
	X\in\mathcal{U}\otimes\mathcal{V}
	\iff
	\{i\in I\mid \{j\in J\mid (i,j)\in X\}\in\mathcal{V}\}
	\in\mathcal{U}
	\]
	for every $X\subseteq I\times J$.
	
	\item The \textit{pseudo-sum} $\mathcal{U}\oplus\mathcal{V}$
	between ultrafilters $\mathcal{U},\mathcal{V}$ on $\mathbb{Z}$
	is defined by setting
	\[
	A\in\mathcal{U}\oplus\mathcal{V}
	\iff
	\{n\in\mathbb{Z}\mid A-n\in\mathcal{V}\}\in\mathcal{U}
	\]
	for every $A\subseteq\mathbb{Z}$, where
	\[
	A-n=\{m\in\mathbb{Z}\mid m+n\in A\}.
	\]
\end{itemize}
It is straightforward to verify that the above constructions indeed define ultrafilters. Further details concerning these operations can be found in \cite{11,12}.

The remainder of the paper is organized as follows. The next section establishes a preliminary ultrafilter characterization of monochromatic configurations associated with arbitrary finite families of functions from $\mathbb N$ to $\mathbb Z$. This result extends Lemma 1.3 of \cite{7}, which characterizes monochromatic arithmetic progressions, to a substantially broader class of configurations. The final section develops the inductive ultrafilter construction and establishes the principal results concerning polynomial monochromatic configurations. It also examines the relationship between the general polynomial construction and the classical arithmetic-progression case. These results demonstrate how algebraic operations on ultrafilters can be employed to investigate polynomial partition-regularity and provide an alternative approach to polynomial extensions of van der Waerden's theorem.
\section{Ultrafilter characterization}
%======================================================================
Let $l\in \mathbb{N}$ and $P_i:\mathbb{N}\to \mathbb{Z}$ be a function for all $i=1,\dots, l$. For each $i=1,\dots, l$, define $S_i:\N\times\N\to\Z$ by
\[
S_i(n,m)=n+P_i(m).
\]

\begin{lemma}\label{lem:char}
The following two properties are equivalent:
\begin{enumerate}[label=\textup{(\arabic*)}]
\item For every finite coloring $\N=C_1\cup\dots\cup C_r$ there exist
  $a,d\in\N$ and a color $C_j$ such that
  $a+P_1(d),\dots,a+P_l(d)\in C_j$.
\item There exists an ultrafilter $\cU$ on $\N\times\N$ such that
  $S_1(\cU)=\dots=S_l(\cU)$ and $\N\in S_1(\cU)$.
\end{enumerate}
\end{lemma}

\begin{proof}
(1)~$\Rightarrow$~(2):
For $A\subseteq\N$ write $A^c=\N\setminus A$, and let
\[
X(A)=\bigl\{(a,d)\in\N\times\N :
 a+P_i(d)\in A \text{ for all } i=1,\dots,l,\ \text{ or }\
 a+P_i(d)\in A^c \text{ for all } i=1,\dots,l\bigr\}.
\]
If $(a,d)\in X(A)$, then in particular $a+P_i(d)\in\N$ for all $i$.

The finite intersection property holds for the family $\{X(A): A\subseteq\N\}$.
Let $A_1,\dots,A_n\subseteq\N$. For each function 
$\alpha:\{1,\dots,n\}\to\{+,-\}$ put $E_\alpha=\bigcap_{j=1}^n A_j^{\alpha(j)}$,
where $A^+=A$ and $A^-=A^c$ for any $A\subseteq \mathbb{N}$. The sets $E_\alpha$ form a finite coloring of
$\N$. By (1) there are $a,d\in\N$ and $\alpha$ with $a+P_i(d)\in E_\alpha$ for all
$i$. For each $i$, $E_\alpha\subseteq A_i^{\alpha(i)}$, so the numbers
$a+P_1(d),\dots,a+P_l(d)$ are all in $A_i$ or all in $A_i^c$. Thus
$(a,d)\in X(A_1)\cap\dots\cap X(A_n)$, which proves the claim.

Let $\cU$ be an ultrafilter on $\N\times\N$ containing every $X(A)$. As $X(\N)\subseteq S_i^{-1}(\N)$ and $X(\N)\in\cU$, $\N\in S_i(\cU)$ for every $i$. Also, all the $S_i(\cU)$ coincide. If not, then $S_i(\cU)\neq S_j(\cU)$ for some
$i,j$. Then there is $B\subseteq\Z$ with $B\in S_i(\cU)$ and
$\Z\setminus B\in S_j(\cU)$, so
\[
Z=S_i^{-1}(B)\cap S_j^{-1}(\Z\setminus B)\in\cU.
\]
Let $A=B\cap\N$. Since $X(A)\in\cU$, one can pick $(a,d)\in Z\cap X(A)$. Both
$a+P_i(d)$ and $a+P_j(d)$ lie in $\N$ because $(a,d)\in X(A)$. Since
$(a,d)\in Z$, it follows that $a+P_i(d)\in B\cap\N=A$ and
$a+P_j(d)\in\N\setminus B=A^c$. This contradicts $(a,d)\in X(A)$.

\smallskip

(2)~$\Rightarrow$~(1).
Let $\cV=S_1(\cU)=\dots=S_l(\cU)$, and let $\N=C_1\cup\dots\cup C_r$ be a
finite coloring. Since $\N\in\cV$, some color $C=C_i$ belongs to $\cV$. For
every $i$, $C\in S_i(\cU)$, that is, $S_i^{-1}(C)\in\cU$. Hence
\[
\bigcap_{i=1}^{l}S_i^{-1}(C)\in\cU,
\]
so this set is nonempty. Any element $(a,d)$ of it satisfies
$a+P_i(d)\in C$ for all $i=1,\dots,l$.
\end{proof}

\begin{remark}
	The condition $\N\in S_1(\cU)$ says that the common image is really an
	ultrafilter on $\N$. It holds automatically if some $P_i$ is the zero
	polynomial, since then $S_i(n,m)=n\in\N$. Lemma~1.3 of \cite{7} is the
	special case of the polynomials $0,x,2x,\dots,(l-1)x$.
\end{remark}
\begin{remark}
The proof uses neither $P_i(0)=0$ nor the fact that the $P_i$ are
polynomials: the equivalence holds for arbitrary functions $P_i:\N\to\Z$. The
hypothesis $P_i(0)=0$ matters for whether (1) and (2) are \emph{true}. For
example, for the constants $P_1=0$ and $P_2=1$, coloring by parity shows that
(1) fails.
\end{remark}

%======================================================================
\section{The polynomial Van der Waerden theorem}
%======================================================================

Before commencing this section, let's introduce some notation that will be maintained throughout the section. Denote the set of all non-empty finite subset of $\Z[x]$ of polynomials vanishing at $0$ by $\mathcal{P}_f^0(\Z[x])$.  For any $\cA\in \mathcal{P}_f^0(\Z[x])$, let $S(\cA)$ be the statement:
\begin{quote}
For every finite coloring of $\Z$ there are $a\in\Z$ and $d\in\N$ such that
$a$ and all $a+P(d)$, $P\in\cA$, have the same color.
\end{quote}

For a polynomial $R\in \Z[x]$, define a function $S_R:\Z\times\N\to\Z$ by $S_R(n,m)=n+R(m)$. In
particular $S_0(n,m)=n$.

\begin{lemma}\label{lem:A}
Let $\cR$ be a possibly infinite set of integer polynomials vanishing at $0$
such that $S(F)$ holds for every finite $F\subseteq\cR$. Then there is an
ultrafilter $\cW$ on $\Z\times\N$ with $S_R(\cW)=S_0(\cW)$ for all $R\in\cR$.
\end{lemma}

\begin{proof}
In this proof $A^c=\Z\setminus A$. For finite $F\subseteq\cR$ and
$A\subseteq\Z$, let $X_F(A)$ be the set of all $(a,d)\in\Z\times\N$ such that
$a$ and all $a+R(d)$, $R\in F$, are all in $A$ or all in $A^c$. These sets $X_F(A)$ have the finite intersection property. Given
$X_{F_1}(A_1),\dots,X_{F_n}(A_n)$, color $\Z$ by the sets
$\bigcap_{i=1}^n A_i^{\alpha(i)}$, $\alpha:\{1,\dots,n\}\to\{+,-\}$, and apply
$S(F_1\cup\dots\cup F_n)$. The resulting $(a,d)$ lies in every
$X_{F_i}(A_i)$.

Let $\cW$ be an ultrafilter containing all the sets $X_F(A)$. If
$S_R(\cW)\neq S_0(\cW)$ for some $R\in\cR$, pick $A\in S_0(\cW)$ with
$A^c\in S_R(\cW)$. Then $S_0^{-1}(A)\cap S_R^{-1}(A^c)\in\cW$ is disjoint from
$X_{\{R\}}(A)\in\cW$, a contradiction.
\end{proof}

\begin{lemma}\label{lem:B}
Let $\cW$ be an ultrafilter on a non-empty set $I$, and for $j=1,\dots,r$ let
$g_j:I^j\to\Z$ be a function, where $I^j$ denotes the Cartesian products $\underbrace{I\times \cdots \times I}_{j\text{times}}$. Suppose there are ultrafilters $\cG_1,\dots,\cG_r$ on $\Z$
such that, for \emph{every} fixed $(w_1,\dots,w_{j-1})\in I^{j-1}$, the image
of $\cW$ under $w\mapsto g_j(w_1,\dots,w_{j-1},w)$ is $\cG_j$. Then the image
of $\cW\tens{r}$ under
\[
T_r(w_1,\dots,w_r)=\sum_{j=1}^r g_j(w_1,\dots,w_j)
\]
is $\cG_1\oplus\dots\oplus\cG_r$, where $\cW\tens{r}$ is the tensor product $\underbrace{\cW\otimes \cdots \otimes \cW}_{r\text{times}}$.
\end{lemma}

\begin{proof}
Let's induct on $r$. The case $r=1$ is clear. Let $r>1$ and write
$w'=(w_1,\dots,w_{r-1})$. Since $\cW\tens{r}=\cW\tens{(r-1)}\otimes\cW$, for
every $E\subseteq\Z$
\begin{align*}
E\in T_r(\cW\tens{r})
&\iff \bigl\{w' \in I^{r-1}: \{w \in I: g_r(w',w)\in E-T_{r-1}(w')\}\in\cW\bigr\}
   \in\cW\tens{(r-1)}\\
&\iff \{w' \in I^{r-1}: E-T_{r-1}(w')\in\cG_r\}\in\cW\tens{(r-1)}\\
&\iff \{n\in\Z : E-n\in\cG_r\}\in T_{r-1}(\cW\tens{(r-1)})
   =\cG_1\oplus\dots\oplus\cG_{r-1}\\
&\iff E\in\cG_1\oplus\dots\oplus\cG_r. \qedhere
\end{align*}
\end{proof}

\begin{definition}
For $i\ge1$ and $\cA\in \mathcal{P}_f^0(\Z[x])$, let $w_i(\cA)$  be the cardinality of the set of leading coefficients of polynomials of degree $i$ in $\cA$. If $\cA$ contains no polynomial of degree $i$, $w_i(\cA)=0$. Now define $\cB\prec\cA$ if the
sequences $(w_i(\cA))_{i\in \N}$ and $(w_i(\cB))_{i\in \N}$ are different and, at the largest index $i$ at which they differ, 
\[w_i(\cB)<w_i(\cA).\] 
\end{definition}

Since $\cA$ is finite, the sequence  $(w_i(\cA))_{i\in \N}$ is finitely supported and consists of non-negative integers. The collection of all finitely supported sequences of non-negative integers is well ordered under the ordering, where two sequences are compared at the largest index at which they differ. Consequently, the collection of weight sequences $\{(w_i(\cA))_{i\in \N}: \cA\in \mathcal{P}_f^0(\Z[x])\}$ is also well-ordered under this ordering. So one may prove
$S(\cA)$ by induction along $\prec$.

\begin{theorem}\label{thm:Z}
$S(\cA)$ holds for every finite set $\cA\subseteq\Z[x]$ of polynomials vanishing
at $0$.
\end{theorem}

\begin{proof}
If $\cA$ contains no nonzero polynomial, $S(\cA)$ is trivial. Otherwise,
discarding $0$, assume that $\cA\neq\emptyset$ consists of nonzero polynomials.
Suppose that $S(\cB)$ holds whenever $\cB\prec\cA$. Choose $Q\in\cA$ of minimal
degree $e$. For $P\in\cA$ and $M\in\{0,1,2,\dots\}$, let
\[
R_{P,M}(x)=P(M+x)-P(M)-Q(x),
\]
an integer polynomial vanishing at $0$. Let $\cR$ be the set of all the
$R_{P,M}$.

\medskip\noindent
\textbf{Every finite $F\subseteq\cR$ satisfies $F\prec\cA$:}
The polynomial $P(M+x)-P(M)$ has the same degree and leading coefficient as
$P$. Hence:
\begin{itemize}
\item If $\deg P>e$, then $R_{P,M}$ has the same degree and leading coefficient
  as $P$.
\item If $\deg P=e$ and $P,Q$ have different leading coefficients $p\neq q$,
  then $R_{P,M}$ has degree $e$ and leading coefficient $p-q$.
\item If $\deg P=e$ and the leading coefficients of $P,Q$ agree, then $R_{P,M}$
  is $0$ or has degree less than $e$.
\end{itemize}
So $w_i(F)\le w_i(\cA)$ for $i>e$ and $w_e(F)\le w_e(\cA)-1$. Therefore
$F\prec\cA$.

\medskip
By the inductive hypothesis, $S(F)$ holds for every finite $F\subseteq\cR$.
Lemma~\ref{lem:A} gives an ultrafilter $\cW$ on $\Z\times\N$ such that
\[
\cV=S_0(\cW)=S_R(\cW)\qquad\text{for all }R\in\cR.
\]
Let also $\cU=S_{-Q}(\cW)$, the image of $\cW$ under
$(n,m)\mapsto n-Q(m)$. Suppose $\Z=C_1\cup\dots\cup C_r$ is a finite coloring. For $s=0,1,\dots,r$ let
\[
\cZ_s=\cU\psum{s}\oplus\cV\psum{(r-s)},
\]
omitting a factor with exponent $0$,  where $\cU\psum{n}=\underbrace{\cU\oplus \cdots \oplus \cU}_{n\text{times}}$. Each of these $r+1$ ultrafilters contains
one of the $r$ colors, so by the pigeonhole principle there are $p<q$ and a color $C$ with
$C\in\cZ_p\cap\cZ_q$.

For $w=((n_1,m_1),\dots,(n_r,m_r))\in(\Z\times\N)^r$ define
\[
y(w)=\sum_{j=1}^q (n_j-Q(m_j))+\sum_{q<j\le r}n_j,\qquad
M_j=\sum_{p<i\le j}m_i\quad(p\le j\le q),
\]
so that $M_p=0$.

\smallskip
\emph{\textbf{(i) The image of $\cW\tens{r}$ under $y$ is $\cZ_q$:}}
Apply Lemma~\ref{lem:B} with $g_j((n_1,m_1),\dots,(n_j,m_j))=n_j-Q(m_j)=S_{-Q}(n_j,m_j)$ for $j\le q$ and $g_j((n_1,m_1),\dots,(n_j,m_j))=n_j=S_0(n_j,m_j)$ for
$j>q$. Since $\cU=S_{-Q}(\cW)$ and $\cV=S_0(\cW)$, the corresponding images of $\cW$ are $\cU$ for $j\le q$ and $\cV$ for $j> q$. Therefore, $y(\cW\tens{r})=\cZ_q$.

\smallskip
\emph{\textbf{(ii) For every $P\in\cA$, the image of $\cW\tens{r}$ under
$w\mapsto y(w)+P(M_q)$ is $\cZ_p$:}}
Since $P(M_p)=P(0)=0$, one can write:
\[
P(M_q)=\sum_{j=p+1}^{q}\bigl(P(M_{j-1}+m_j)-P(M_{j-1})\bigr)=\sum_{j=p+1}^{q}\bigl(R_{P,M_{j-1}}(m_j)+Q(m_j))\bigr).
\]
Hence,
\[
y(w)+P(M_q)=\sum_{1\le j\le p}\bigl(n_j-Q(m_j)\bigr)
 +\sum_{p<j\le q}\bigl(n_j+R_{P,M_{j-1}}(m_j)\bigr)
 +\sum_{q<j\le r}n_j .
\]
For $p<j\le q$ the number $M_{j-1}$ depends only on the earlier coordinates.
Once these are fixed, the $j$-th term is $S_R(n_j,m_j)$ with
$R=R_{P,M_{j-1}}\in\cR$, and the image of $\cW$ under it is $\cV$, whatever the
value of $M_{j-1}$. By Lemma~\ref{lem:B} the image is
$\cU\psum{p}\oplus\cV\psum{(r-p)}=\cZ_p$.

Since $C\in\cZ_q$ and $C\in\cZ_p$, by (i) and (ii) the sets
\[
\{w\in(\Z\times\N)^r: y(w)\in C\}\qquad\text{and}\qquad
\{w\in(\Z\times\N)^r: y(w)+P(M_q)\in C\}\quad(P\in\cA)
\]
all belong to $\cW\tens{r}$. They are finitely many, so they have a common
element $w\in(\Z\times\N)^r$. Put
\[
a=y(w),\qquad d=M_q=m_{p+1}+\dots+m_q .
\]
Then $d\in\N$ because $p<q$, and $a\in C$ and $a+P(d)\in C$ for all $P\in\cA$.
This proves $S(\cA)$.
\end{proof}

\begin{theorem}\label{thm:main}
	Let $P_1,\dots,P_l\in\Z[x]$ with $P_j(0)=0$ for all $j$. For every finite
	coloring $\N=C_1\cup\dots\cup C_r$ there are $a,d\in\N$ and a color $C_i$ with
	\[
	a,\ a+P_1(d),\ \dots,\ a+P_l(d)\in C_i .
	\]
	\end{theorem}

\begin{proof}
Let $\cA=\{P_1,\dots,P_l\}$. Call a set
$\{a,a+P_1(d),\dots,a+P_l(d)\}$ with $a\in\Z$ and $d\in\N$ a \emph{pattern}. For some $L\in\N$, every $r$-coloring of $[-L,L]$ has a monochromatic
pattern contained in $[-L,L]$.
Otherwise, for each $L$ there is a coloring $c_L:[-L,L]\to\{1,\dots,r\}$ with
none. Fix a nonprincipal ultrafilter $\cD$ on $\N$ (Corollary 10, \cite{6}). For a fixed $x\in\Z$, the sets $A_i(x)=\{L\ge|x| : c_L(x)=i\}$, form a finite partition of $\{L\in \N:L\ge |x|\}$. Since $\cD$ is a nonprincipal ultrafilter, exactly one of these sets belongs to $\cD$. Now define $c(x)$ to be
the unique color $i\in \{1,\dots, r\}$ satisfying $\{L\ge|x| : c_L(x)=i\}\in\cD$. Consequently, $c:\Z \to \{1,\dots,r\}$ is an $r$-coloring of $\Z$. By
Theorem~\ref{thm:Z}, there exist $a\in \Z$ and $d\in \N$ such that $c$ has a monochromatic pattern $G=\{a,a+P_1(d),\dots,a+P_l(d)\}$. In particular, there exists some $i\in \{1,\dots,r\}$ such that $c(g)=i$ for every $g\in G$. Consequently, $A_i(g)\in \cD$ for all $g\in G$. As $G$ is finite, \[\bigcap_{g\in G}A_i(g)\in \cD.\] There is some $L\in \N$ such that  $G\subseteq[-L,L]$ and $c_L(g)=i$ for each $g\in G$. For this $L$, the pattern $G$ is monochromatic for $c_L$, a
contradiction.

\medskip
Now let $c'$ be an $r$-coloring of $\N$. Apply the above to the coloring
$x\mapsto c'(x+L+1)$ of $[-L,L]$. If the pattern found is given by $(a',d)$, put
$a=a'+L+1$. Then $a,d\in\N$, and $a,a+P_1(d),\dots,a+P_l(d)$ lie in $\N$
and have the same $c'$-color.
\end{proof}

\begin{remark}
For $\cA=\{x,2x,\dots,l x\}$ and $Q=x$ we get $R_{jx,M}=(j-1)x$, which does
not depend on $M$. The inductive hypothesis is then the case of progressions
one term shorter, as in Theorem~2.1 of \cite{7}. In general polynomials are
not additive, so $P(m_{p+1}+\dots+m_q)$ does not split into separate terms. The
shifts $M$ in $R_{P,M}$ compensate for this, which is why $\cW$ must handle
infinitely many polynomials at once.
\end{remark}

\end{document}